\documentclass[11pt,a4paper]{article}

\usepackage[T1]{fontenc}
\usepackage[utf8]{inputenc}
\usepackage{lmodern}
\usepackage{amsmath,amssymb,amsthm}
\usepackage[margin=22mm]{geometry}
\usepackage{microtype}
\usepackage{xcolor}
\usepackage[pagebackref]{hyperref}

\newtheorem{definition}{Definition}[section]
\theoremstyle{remark}
\newtheorem{remark}[definition]{Remark}

\theoremstyle{plain}

\newtheorem{thrm}{Theorem}
\newtheorem{ex}[thrm]{Example}
\newtheorem{lem}[thrm]{Lemma}
\newtheorem{cor}[thrm]{Corollary}

\newtheorem{prop}[thrm]{Proposition}
\newtheorem*{theorem-non}{Theorem}

\def \Dj{\mbox{\raise0.3ex\hbox{-}\kern-0.4em D}}
\newcommand{\hpoluc}{h_{\mathrm{pol}}^{\mathrm{uc}}}
\newcommand{\hpolB}{h_{\mathrm{pol}}^{\mathrm{B}}}

\newcommand{\NW}{\mathrm{NW}}

\begin{document}

\title{On Bowen polynomial entropy\\[3pt]}
\author{Ma\v{s}a \Dj ori\'c
Matemati\v{c}ki institut SANU\\
Knez Mihailova 36\\
11000 Beograd\\
Serbia\\
masha@mi.sanu.ac.rs\\ \and
Jelena Kati\'c\\
Matemati\v cki fakultet\\
Studentski trg 16\\
11000 Beograd\\
Serbia\\
jelena.katic@matf.bg.ac.rs \and
Bojana Laskovi\'c\\
Matemati\v cki fakultet\\
Studentski trg 16\\
11000 Beograd\\
Serbia\\
bojana.laskovic@gmail.com \and
Milan Peri\'c\\
Matemati\v cki fakultet\\
Studentski trg 16\\
11000 Beograd\\
Serbia\\
milan.peric@matf.bg.ac.rs 
}

\maketitle

\begin{abstract}
We study Bowen polynomial entropy and its relationship
with upper capacity polynomial entropy. We investigate
the role of the non-wandering set and show that, unlike
topological entropy, Bowen polynomial entropy cannot
in general be recovered from the restriction of the
map to its non-wandering set. We also give a necessary
and sufficient condition for the equality of the two
polynomial entropies in the case of finite positive
upper capacity polynomial entropy. By establishing a
connection with Hausdorff and upper box-counting
dimensions, we construct homeomorphisms with prescribed
values of both entropies. Finally, we study the
behaviour of Bowen polynomial entropy under direct
products and show that it is not additive.
\end{abstract}

\medskip



\section{Introduction}

Topological entropy is one of the most widely used
quantities for measuring the complexity of a dynamical
system. However, many dynamical systems have zero
topological entropy and yet exhibit substantially
different dynamical behaviour. One way to distinguish
between such systems is to study the polynomial,
rather than exponential, growth of the number of
distinguishable orbit segments. This is the idea
behind polynomial entropy.

Two notions of polynomial entropy were introduced
by Marco in the context of integrable Hamiltonian
systems (see \cite{M1,M2}).
The first one, usually referred to simply as
polynomial entropy, will be called upper capacity
polynomial entropy throughout this paper.
The second one, introduced by Marco under the name
of weak polynomial entropy, corresponds to the
Bowen polynomial entropy considered here.

The distinction between these two notions is
analogous to the distinction between the upper
capacity and Bowen definitions of topological
entropy. In the former case, the complexity of
a system is measured by considering orbit segments
of the same length, whereas in the latter case
one allows orbit segments of different lengths
in a covering. Although the two definitions of
topological entropy give the same value on the
whole compact phase space, this is no longer
the case for polynomial entropy.

While upper capacity polynomial entropy has been
studied in various settings, considerably less
is known about Bowen polynomial entropy
(see \cite{LZ,LP,LZ2}).
In this paper, we are interested in the relationship
between these two quantities, as well as in the
extent to which some of the classical properties
of topological entropy remain valid for Bowen
polynomial entropy.

We begin by recalling the definitions and some
basic properties of both polynomial entropies.
A first difference between them can already be
observed in the presence of wandering points.
For a homeomorphism of a compact metric space,
the existence of a wandering point implies that
its upper capacity polynomial entropy is at least
one. We show that no analogous conclusion can
be drawn for Bowen polynomial entropy. In fact,
the Bowen polynomial entropy of every
homeomorphism of a compact interval is zero.

This naturally leads to the question of the role
of the non-wandering set. We prove that if the
non-wandering set of a continuous map of a compact
metric space is finite, then its Bowen polynomial
entropy is zero. On the other hand, we construct
a homeomorphism of the closed annulus whose Bowen
polynomial entropy is positive, although its
restriction to the non-wandering set is the
identity. Thus, unlike topological entropy,
Bowen polynomial entropy cannot in general be
computed by restricting the map to its
non-wandering set.

Since Bowen polynomial entropy is always bounded
above by upper capacity polynomial entropy, it
is natural to ask under which conditions the
two quantities coincide. Using a dynamical
version of the Frostman lemma, we give a necessary
and sufficient condition for their equality in
the case of finite positive upper capacity
polynomial entropy.

The question of how different the two entropies
can be leads us to a connection with fractal
geometry. Given a nonempty compact set
$A\subseteq[0,1]$, we consider the homeomorphism
$f_A$ of $A\times\mathbb{S}^1$ defined by
$$f_A(x,\theta):=(x,\theta+x\mod 1).$$
We show that
$$    \hpolB(f_A)=\dim_H A,
    \qquad
    \hpoluc(f_A)
    =\overline{\dim}_B A,$$
where $\dim_H$ and $\overline{\dim}_B$ denote
the Hausdorff and upper box-counting dimensions,
respectively.

This construction allows us to use known results
from fractal geometry to obtain examples with
prescribed values of both polynomial entropies.
More precisely, for every pair of real numbers
$0\leqslant a\leqslant b\leqslant 1$, we obtain a homeomorphism
of a compact metric space whose Bowen polynomial
entropy is equal to $a$ and whose upper capacity
polynomial entropy is equal to $b$. Moreover,
every point of the space is recurrent.
In particular, the difference between the two
entropies need not arise from the presence of
wandering points.

Finally, we consider the behaviour of Bowen
polynomial entropy under direct products.
We establish the inequality
$$
    \hpolB(f\times g)
    \leqslant
    \hpolB(f)
    +\hpoluc(g).
$$
The connection with fractal dimensions described
above also provides a way of constructing
examples for which Bowen polynomial entropy
is not additive. In particular, we obtain two
homeomorphisms $f$ and $g$ of compact metric
spaces such that
$$
    \hpolB(f)
    =\hpolB(g)=0,
    \qquad
   \hpolB(f\times g)=1.
$$
The same example shows that the preceding
upper bound is sharp.
\section{Preliminaries}

The upper capacity polynomial entropy, or simply polynomial entropy, as it is usually referred to, is a well-known quantity, with a significant number of papers written about its properties and computations. On the other hand, there are only a few papers on the Bowen polynomial entropy (see \cite{LZ}, \cite{LP} and \cite{LZ2}). In this section, we will define the Bowen polynomial entropy, list some known properties, and complement them with new propositions, examples and counterexamples.

\subsection{Upper capacity polynomial entropy}

Let $\left(X,d\right)$ be a compact metric space, and $f:X\rightarrow X$ a continuous map. Denote by $d_n^f(x,y)$ the Bowen (dynamic) metric (induced by $f$ and $d$):
$$
d_n^f(x,y):=\max\limits_{0\leqslant k\leqslant n-1}d(f^k(x),f^k(y)).
$$
For $\varepsilon>0$, we say that a finite set $E\subset X$ is \textit{$(n,\varepsilon)$-separated} if for every $x,y \in E$, $x\neq y$, we have $d_n^f(x,y)\geqslant \varepsilon$. Fix $Y\subseteq X$. Let $\mathrm{sep}(n,\varepsilon;Y)$ denote the maximal cardinality of an $(n,\varepsilon)$-separated set $E$, contained in $Y$. For every $\varepsilon>0$ and every nonempty
subset $Y\subseteq X$, set
$$\hpoluc(f;Y,\varepsilon)
:=\limsup_{n\to\infty}
\frac{\log \mathrm{sep}(n,\varepsilon;Y)}{\log n}.$$

\begin{definition}\label{upper-capacity-polynomial}  
The upper capacity polynomial entropy of the map
$f$ on the set $Y$ is defined by
$$\hpoluc(f;Y)
:=\lim_{\varepsilon\to 0^+}
\hpoluc(f;Y,\varepsilon)
\in[0,\infty].$$
\end{definition}
If $X=Y$ we abbreviate $\hpoluc(f):=\hpoluc(f;X)$.

We can also define the polynomial entropy as follows. Let $\mathrm{span}(n,\varepsilon;Y)$ denote the minimal number of open balls of radius $\varepsilon$ (with respect to $d_n^f$) that cover $Y$ (the centres of the balls are not necessarily elements of $Y$). Denote by $\mathrm{cov}(n,\varepsilon;Y)$ the minimal number of sets $Y_j$ needed to cover
$Y$ such that $d_n^f(x,y)<\varepsilon$
for all $x,y\in Y_j$.

From the following sequence of inequalities
$$\mathrm{cov}(n,2\varepsilon;Y)\leqslant \mathrm{span}(n,\varepsilon;Y)\leqslant \mathrm{sep}(n,\varepsilon;Y)\leqslant \mathrm{cov}(n,\varepsilon;Y)$$ we conclude that
$$\hpoluc(f;Y)=\lim\limits_{\varepsilon \to 0^+}\limsup\limits_{n\rightarrow \infty}\frac{\log \mathrm{span}(n,\varepsilon;Y)}{\log n}=\lim\limits_{\varepsilon \to 0^+}\limsup\limits_{n\rightarrow \infty}\frac{\log \mathrm{cov}(n,\varepsilon;Y)}{\log n}.$$

If $X=Y$ we abbreviate  $\mathrm{span}(n,\varepsilon):=\mathrm{span}(n,\varepsilon;X)$ etc. We list some of the most important properties of the upper capacity polynomial entropy (for proofs see Propositions $1-4$ in \cite{M2}):
\begin{itemize}
\item[(1)] $\hpoluc(f^k)=\hpoluc(f)$, for any $k\geqslant 1$.
\item[(2)] If $Y\subset X$ is a closed, $f$-invariant set, then $\hpoluc(f;Y)=\hpoluc(f|_Y)$.
\item[(3)] If $Y=\bigcup_{j=1}^mY_j$ where $Y_j$ are $f$-invariant, then $\hpoluc(f;Y)=\max\{\hpoluc(f;Y_j)\mid j=1,\ldots,m\}$\label{finite-union}.\label{(3)}
\item[(4)] $\hpoluc(f)$ does not depend  on the choice of a compatible metric but only on the induced topology.
\item[(5)] $\hpoluc(\cdot)$ is a \textit{conjugacy invariant} (meaning that if $f:X\to X$, $g:X'\to X'$, $\varphi:X\to X'$ is a homeomorphism of compact spaces and $g\circ\varphi=\varphi\circ f$, then $\hpoluc(f)=\hpoluc(g)$).
\item[(6)] If $f:X\to X$ and $g:X'\to X'$ are \textit{semiconjugate}, meaning that $\varphi:X\to X'$ is a continuous surjective map of compact spaces and $g\circ\varphi=\varphi\circ f$, then $\hpoluc(f)\geqslant \hpoluc(g)$.
\end{itemize}

In contrast to the topological entropy, the upper capacity polynomial entropy is influenced by the existence of wandering points. The following lemma is the most basic illustration of this fact (see Proposition 2.1 in~\cite{L}).
\begin{lem}\label{lem:Lab}
Let $X$ be a compact metric space and $f:X\to X$ a homeomorphism. If $f$ possesses a wandering point, then $\hpoluc(f)\geqslant1$.
\end{lem}

Unlike the classical topological entropy, the upper
capacity polynomial entropy does not satisfy a
variational principle of the usual form (see Section 1 and Proposition 2.6 in \cite{M1}). Moreover, it is not countably stable (see Section 2.4 in \cite{M1}), even when restricted
to countable unions of compact invariant sets.
Namely, if
\[
    X=\bigcup_{i=1}^{\infty}X_i,
\]
where each $X_i$ is compact and $f$-invariant,
the equality
\[
    \hpoluc(f)
    =
    \sup_{i\geqslant 1}
    \hpoluc(f;X_i)
\]
does not necessarily hold.

\subsection{Bowen polynomial entropy}

Let $(X,d)$ be a compact metric space and let $f:X\to X$ be a continuous map. Throughout this section, $Z\subseteq X$ is a nonempty
subset, not necessarily closed or invariant. For $n\geqslant 1$, recall that we defined the \emph{Bowen metric} as follows:
\[
 d_n(x,y)=\max_{0\leqslant k<n}d\bigl(f^k(x),f^k(y)\bigr),
 \qquad x,y\in X.
\]
The corresponding open \emph{Bowen ball} is
$$B_n(x,\varepsilon)
 :=\{y\in X:d_n(x,y)<\varepsilon\},
 \qquad \varepsilon>0.$$

Whenever necessary, we indicate the underlying map
by writing $d_n^f$ and $B_n^f$ instead of $d_n$ and
$B_n$, respectively.
 
The following definition is an analogue of Bowen's definition of topological entropy (see \cite{B,LZ,M1,M2}).

\begin{definition}
Fix $s\geqslant0$, $N\geqslant2$ and $\varepsilon>0$.  Define
\begin{equation}\label{eq:bowen-polynomial-content}
 \mathcal M_{\mathrm{pol}}(f,Z;s,N,\varepsilon)
 :=\inf\left\{
   \sum_{i}n_i^{-s}\mid 
   Z\subseteq\bigcup_i B_{n_i}(x_i,\varepsilon),\;
   x_i\in X,\; n_i\geqslant N
 \right\},
\end{equation}
where the infimum is taken over all finite or countable families of
Bowen balls satisfying the indicated conditions. Such coverings will be called {\it admissible}. Set
$$
\mathcal M_{\mathrm{pol}}(f,Z;s,\varepsilon)
 :=\lim_{N\to\infty}
    \mathcal M_{\mathrm{pol}}(f,Z;s,N,\varepsilon).$$
This limit exists in $[0,+\infty]$ because the quantity in
\eqref{eq:bowen-polynomial-content} is a nondecreasing function of $N$.
For fixed $\varepsilon>0$, let
$$\hpolB(f;Z,\varepsilon)
 :=\inf\bigl\{s\geqslant0\mid 
     \mathcal M_{\mathrm{pol}}(f,Z;s,\varepsilon)=0\bigr\},$$
with $\inf\emptyset=+\infty$.  The \emph{Bowen polynomial entropy}
of $f$ on $Z$ is
\begin{equation}\label{eq:bowen-polynomial}
\displaystyle
 \hpolB(f;Z)
 :=\lim_{\varepsilon\to0^+}\hpolB(f;Z,\varepsilon).
\end{equation}
\end{definition}

If $Z=X$, we abbreviate
$\hpolB(f):=\hpolB(f;X)$ and
$\hpolB(f,\varepsilon):=\hpolB(f;X,\varepsilon)$.

Let us briefly explain the difference between
the two notions of polynomial entropy:
upper capacity and Bowen polynomial entropy.
In Definition \ref{upper-capacity-polynomial} all orbit segments have the
same length $n$.  In \eqref{eq:bowen-polynomial-content} the lengths
$n_i$ may vary from one Bowen ball to another; a ball of length $n_i$
has weight $n_i^{-s}$.  The parameter $s$ determines the critical
polynomial scale. \\

Marco introduced weak polynomial entropy $h_{\mathrm{pol}}^*$ in \cite{M1}. His definition agrees with Bowen polynomial entropy on the whole compact space:
$$h_{\mathrm{pol}}^*(f)=\hpolB(f).$$
The same construction can naturally be extended to an arbitrary nonempty subset $Z\subseteq X$ (not necessarily compact or invariant) by replacing the requirement that the dynamical balls cover $X$ with the requirement that they cover $Z$. The resulting weak polynomial entropy of $Z$ agrees with Bowen polynomial entropy:
$$h_{\mathrm{pol}}^*(f;Z)=\hpolB(f;Z).$$

We will now list some of the most important properties of the Bowen polynomial entropy, as we did for the upper capacity polynomial entropy. We start with the properties that follow directly from the Carathéodory construction. For proofs, see \cite{LZ}.

\begin{prop}
Let $(X,d)$ be a compact metric space and let $f:X\to X$ be a continuous map. All subsets under consideration are assumed
to be nonempty.
\begin{itemize}
\item[(1)] For $Z_1\subseteq Z_2\subseteq X$, we have $\hpolB(f;Z_1)\leqslant\hpolB(f;Z_2)$.
\item[(2)] For every $\varepsilon>0$ and
$Z=\bigcup_{i=1}^{\infty}Z_i$, we have
$$\hpolB(f;Z,\varepsilon)
=\sup_{i\geqslant 1}
\hpolB(f;Z_i,\varepsilon).$$
Consequently,
  $$\hpolB(f;Z)
=\sup_{i\geqslant 1}\hpolB(f;Z_i).$$  
\item[(3)] If $Z\subseteq X$ is a countable set, then $\hpolB(f;Z)=0$.
\item[(4)] For every nonempty subset $Z\subseteq X$ and every 
$\varepsilon>0$, we have
$$\hpolB(f;Z,\varepsilon)
\leqslant \hpoluc(f;Z,\varepsilon).$$
Consequently,
$$\hpolB(f;Z)
\leqslant \hpoluc(f;Z)
\leqslant \hpoluc(f;X).$$
 
\end{itemize}
\end{prop}

\begin{proof}
We only prove properties (2) and (4). Property (2) follows from the countable subadditivity of
$\mathcal M_{\mathrm{pol}}$ at a fixed scale $\varepsilon$
(see \cite[Proposition~2.2(2)]{LZ}).

 To prove (4), fix $\varepsilon>0$ and let
$s>\hpoluc(f;Z,\varepsilon)$.
Choose $t$ such that
$$\hpoluc(f;Z,\varepsilon)<t<s.$$
By the definition of upper capacity polynomial
entropy and the inequality
$\mathrm{span}(n,\varepsilon;Z)
\leqslant\mathrm{sep}(n,\varepsilon;Z)$,
for every sufficiently large $n$ we have
$$\mathrm{span}(n,\varepsilon;Z)\leqslant n^t.$$
Since a covering by Bowen balls of equal length 
$n\geqslant N$ is admissible, we obtain
$$\mathcal M_{\mathrm{pol}}(f,Z;s,N,\varepsilon)
\leqslant \mathrm{span}(n,\varepsilon;Z)n^{-s}
\leqslant n^{t-s}.$$
Letting $n\to\infty$, we obtain
$\mathcal M_{\mathrm{pol}}(f,Z;s,N,\varepsilon)=0$.
Since $N$ was arbitrary, we have
$\mathcal M_{\mathrm{pol}}(f,Z;s,\varepsilon)=0$.
Consequently,
$$\hpolB(f;Z,\varepsilon)
\leqslant \hpoluc(f;Z,\varepsilon).$$
The remaining inequalities follow by letting
$\varepsilon\to 0^+$ and using the monotonicity of the upper
capacity polynomial entropy. 
\end{proof}

\begin{prop}\label{prop:properties}
Let $(X,d)$ be a compact metric space and let $f:X\to X$ be a continuous map.
\begin{itemize}
\item[(1)] $\hpolB(f)$ does not depend on the choice of a compatible metric, but only on the induced topology.
\item[(2)] $\hpolB(\cdot)$ is a \textit{conjugacy invariant} (meaning that  if $f:X\to X$, $g:X'\to X'$, $\varphi:X\to X'$ is a homeomorphism of compact spaces and $g\circ\varphi=\varphi\circ f$, then $\hpolB(f)=\hpolB(g)$).
\item[(3)] If $f:X\to X$ and $g:X'\to X'$ are \textit{semiconjugate}, meaning that $\varphi:X\to X'$ is a continuous surjective map of compact spaces and $g\circ\varphi=\varphi\circ f$, then $\hpolB(f)\geqslant \hpolB(g)$. Specifically, for every nonempty subset $Z\subseteq X$, we have  $\hpolB(f;Z)\geqslant \hpolB(g;\varphi(Z))$.
\item[(4)] $\hpolB(f^k;Z)=\hpolB(f;Z)$,
for every nonempty subset $Z\subseteq X$
and every integer $k\geqslant 1$.
\item[(5)] $\hpolB(f;Z)=\hpolB(f;f(Z))$,
for every nonempty subset $Z\subseteq X$.
\end{itemize}
\end{prop}

\begin{proof} Firstly, let us prove the third property for an arbitrary nonempty $Z\subseteq X$. Let $\varepsilon>0$. Since $X$ is compact and $\varphi$ is continuous, $\varphi$ is uniformly continuous. Hence there exists $\delta>0$ such that
$$d_X(x,y)<\delta\quad\Rightarrow\quad d_{X'}(\varphi(x),\varphi(y))<\varepsilon.$$ 
We claim that for every $n\geqslant 2$ and $x\in X$:
$$\varphi\bigl(B_n^f(x,\delta)\bigr)\subseteq B_n^g(\varphi(x),\varepsilon).$$
Indeed, if $y\in B_n^f(x,\delta)$, then $d_X(f^k(x),f^k(y))<\delta$, for $0\leqslant k<n$. Using the relation $\varphi\circ f^k=g^k\circ\varphi$, we obtain
$$d_{X'}(g^k(\varphi(x)),g^k(\varphi(y)))=d_{X'}(\varphi(f^k(x)),\varphi(f^k(y)))<\varepsilon,$$
for every $0\leqslant k<n$, proving the claim.

Now let $s\geqslant 0$ and $N\geqslant 2$. Consider an arbitrary finite or countable cover of $Z$ of the form
$$Z\subseteq\bigcup_i B_{n_i}^f(x_i,\delta),\qquad n_i\geqslant N.$$
By the inclusion above, we obtain:
$$\varphi(Z)\subseteq\bigcup_i B_{n_i}^g(\varphi(x_i),\varepsilon),$$
so every admissible cover of $Z$ induces an admissible cover of $\varphi(Z)$ with the same lengths $n_i$. Consequently,
$$\mathcal{M}_{\mathrm{pol}}(g,\varphi(Z);s,N,\varepsilon)\leqslant\mathcal {M}_{\mathrm{pol}}(f,Z;s,N,\delta).$$
Letting $N\to\infty$, we obtain $\mathcal {M}_{\mathrm{pol}}(g,\varphi(Z);s,\varepsilon)\leqslant\mathcal {M}_{\mathrm{pol}}(f,Z;s,\delta)$. It follows that
$\hpolB(g;\varphi(Z),\varepsilon)\leqslant\hpolB(f;Z,\delta)$. Since $\hpolB(f;Z,\delta)\leqslant\hpolB(f;Z)$, we conclude that
$$\hpolB(g;\varphi(Z),\varepsilon)\leqslant\hpolB(f;Z),$$
for every $\varepsilon>0$. Finally, letting $\varepsilon\to 0^+$ yields
$$\hpolB(g;\varphi(Z))\leqslant\hpolB(f;Z).$$

Let us now prove the fourth property. Fix $k\geqslant 1$. By compactness of $X$ and continuity of $f$, for every $\varepsilon>0$ there exists $\delta>0$ such that
$$d(x,y)<\delta\quad\Rightarrow\quad d(f^j(x),f^j(y))<\varepsilon,$$
for $0\leqslant j<k$. Consequently, for every $x\in X$ and $n\geqslant1$, we obtain the following sequence of inclusions:

\begin{equation}\label{eq:balls}
  B_n^{f^k}(x,\delta)\subseteq B_{kn}^f(x,\varepsilon) \subseteq B_n^{f^k}(x,\varepsilon).
\end{equation}
The first inclusion follows from the choice of $\delta$ 
and the fact that every integer $m$, $0\leqslant m<kn$, 
can be written as $m=ki+j$, with $0\leqslant i<n$ and 
$0\leqslant j<k$, while the second follows directly from 
the definition of the Bowen metric.

Consider a covering of $Z$ by balls $B_{n_i}^{f^k}(x_i,\delta)$ with $n_i\geqslant N$. By~(\ref{eq:balls}), the balls $B_{kn_i}^f(x_i,\varepsilon)$ also cover $Z$.
Since $kn_i\geqslant kN$ and
$$\sum_i(kn_i)^{-s}=k^{-s}\sum_i n_i^{-s},$$
taking the infimum over all admissible coverings yields
$$\mathcal {M}_{\mathrm{pol}}(f,Z;s,kN,\varepsilon)
\leqslant k^{-s}\mathcal {M}_{\mathrm{pol}}(f^k,Z;s,N,\delta).$$
Letting $N\to\infty$, we get
$$\mathcal {M}_{\mathrm{pol}}(f,Z;s,\varepsilon)\leqslant k^{-s}\mathcal {M}_{\mathrm{pol}}(f^k,Z;s,\delta).$$
It follows that
$$\hpolB(f;Z)\leqslant \hpolB(f^k;Z).$$

For the reverse inequality, fix $N\geqslant 2k$ and
consider an arbitrary covering of $Z$ by Bowen
balls $B_{m_i}^f(x_i,\varepsilon)$, where
$m_i\geqslant N$. Put
$$n_i:=\left\lfloor\frac{m_i}{k}\right\rfloor.$$
Since $m_i\geqslant 2k$, we have
\[
    \frac{m_i}{2k}\leqslant n_i\leqslant\frac{m_i}{k}.
\]
In particular, $kn_i\leqslant m_i$, and hence
\[
    B_{m_i}^f(x_i,\varepsilon)
    \subseteq B_{kn_i}^f(x_i,\varepsilon)
    \subseteq B_{n_i}^{f^k}(x_i,\varepsilon).
\]
Thus, the balls $B_{n_i}^{f^k}(x_i,\varepsilon)$
also cover $Z$. Moreover,
\[
    n_i^{-s}\leqslant (2k)^s m_i^{-s}.
\]
Since
\[
    n_i\geqslant\left\lfloor\frac{N}{k}\right\rfloor,
\]
taking the infimum over all admissible coverings
of $Z$ yields
$$
    \mathcal {M}_{\mathrm{pol}}\left(f^k,
        Z;s,\left\lfloor\frac{N}{k}\right\rfloor,
        \varepsilon
    \right)
    \leqslant (2k)^s \mathcal M_{\mathrm{pol}}(f,Z;s,N,\varepsilon).$$
Letting $N\to\infty$, we obtain
$$
    \mathcal {M}_{\mathrm{pol}}(f^k,Z;s,\varepsilon)
    \leqslant (2k)^s \mathcal {M}_{\mathrm{pol}}(f,Z;s,\varepsilon).$$
Consequently,
$$    \hpolB(f^k;Z)
    \leqslant \hpolB(f;Z).$$
Combining the two inequalities proves (4).

Finally, let us prove the fifth property.
Applying the argument used in the proof of (3)
to the map $f$ itself, we immediately obtain
$$\hpolB(f;f(Z))
\leqslant \hpolB(f;Z).$$

To prove the reverse inequality, fix $\varepsilon>0$. 
By compactness of $X$, there exists a finite covering 
$U_1,\ldots,U_m$ of $X$ by sets of diameter smaller 
than $\varepsilon$.

Let $s\geqslant 0$ and $N\geqslant 2$, and consider 
an arbitrary admissible covering
$$f(Z)\subseteq\bigcup_i B_{n_i}(x_i,\varepsilon/2),
\qquad n_i\geqslant N.$$
For each $i$ and $j\in\{1,\ldots,m\}$, define
$$V_{ij}:=Z\cap U_j\cap 
f^{-1}(B_{n_i}(x_i,\varepsilon/2)).$$
For any two points $y,z\in V_{ij}$, we have $d(y,z)<\varepsilon$
and $d(f^r(y),f^r(z))<\varepsilon$, $1\leqslant r\leqslant n_i$.
Consequently, each nonempty $V_{ij}$ is contained in 
a Bowen ball of length $n_i+1$ and radius $\varepsilon$, 
centred at an arbitrary point of $V_{ij}$.

Since the sets $V_{ij}$ cover $Z$ and
$$m\sum_i(n_i+1)^{-s}\leqslant m\sum_i n_i^{-s},$$
taking the infimum over all admissible coverings yields
$$\mathcal {M}_{\mathrm{pol}}(f,Z;s,N+1,\varepsilon)
\leqslant m \mathcal {M}_{\mathrm{pol}}(f,f(Z);s,N,\varepsilon/2).$$
Letting $N\to\infty$, we obtain
$$\mathcal {M}_{\mathrm{pol}}(f,Z;s,\varepsilon)
\leqslant m  \mathcal {M}_{\mathrm{pol}}(f,f(Z);s,\varepsilon/2),$$
so
$$\hpolB(f;Z,\varepsilon)
\leqslant \hpolB(f;f(Z),\varepsilon/2).$$
Finally, letting $\varepsilon\to 0^+$, we obtain
$$\hpolB(f;Z)\leqslant \hpolB(f;f(Z)),$$
which completes the proof.\end{proof}

In contrast to the upper capacity polynomial entropy, the existence of a wandering point for a homeomorphism does not guarantee that the Bowen polynomial entropy is greater than or equal to one. The following example will also be of use later.

\begin{ex}\label{ex:x^2}
Let $g:[0,1]\to[0,1]$, $g(x):=x^2$. We will show that $\hpolB(g)=0$. Since $g'(0)=0$, there exists $a\in(0,1)$ such that:
$$x,y\in[0,a)\quad\Rightarrow\quad|g(x)-g(y)|\leqslant|x-y|,$$
so 
$$\hpolB(g;[0,a))\leqslant \hpoluc(g;[0,a))=0.$$
Since 
$$\hpolB(g;[0,a))=\hpolB(g;g^{-1}([0,a)))$$
(by property (5) in Proposition~\ref{prop:properties})  and
$$\bigcup_{n=1}^\infty g^{-n}([0,a))=[0,1),$$ we have
$$\hpolB(g)=\max\left\{
\sup\{\hpolB(g;g^{-n}([0,a)))\mid n\in\mathbb{N}\},
\hpolB(g;\{1\})\right\}=0.$$
It is easy to see that every point of $(0,1)$ is wandering, since $x^2<x$, for all $x\in(0,1)$.
\end{ex}

The proof of the following theorem can be found in \cite{P}. 

\begin{thrm} Let $(X,d)$ be a compact metric space and $f:X\to X$ a continuous map. Then 
$$h_{\mathrm{top}}^{\mathrm{B}}(f)=h_{\mathrm{top}}^{\mathrm{uc}}(f).$$
\end{thrm}

We can see that an analogous theorem for polynomial entropy is not true, even when $f$ is a homeomorphism. Namely, in Example \ref{ex:x^2}, we see that $\hpolB(g)=0$. However, $\hpoluc(g)=1$. We can see this in various ways, but perhaps the simplest one is using the lap number from \cite{GC}. Since $g(x)=x^2$ is monotone on $[0,1]$, its (upper capacity) polynomial entropy is less than or equal to 1. But, as $g$ possesses a wandering point, we have that $\hpoluc(g)=1$.

Looking at Example \ref{ex:x^2}, we may wonder if Bowen polynomial entropy is zero for any homeomorphism of $[0,1]$.

\begin{prop}\label{interval}
For any homeomorphism $f$ of the interval we have $\hpolB(f)=0$.
\end{prop}

\begin{proof}
  Suppose that $f$ is increasing; otherwise,
consider $f^2$.
Since $f$ is the identity on $\mathrm{Fix}(f)$,
we have
$$\hpolB(f;\mathrm{Fix}(f))=0.$$
If $f$ is the identity, there is nothing to prove.

The set
$$A:=[0,1]\setminus\mathrm{Fix}(f)$$
is open and is therefore an at most countable
union of pairwise disjoint open intervals
$(a_n,b_n)$, with $a_n,b_n\in\mathrm{Fix}(f)$.

By countable stability, it suffices to show that
$$\hpolB(f;[a_n,b_n])=0$$
for every such interval.

Theorem 1.8 in~\cite{W} states that any two
homeomorphisms of an interval with only the
endpoints as fixed points are topologically
conjugate. Since we proved in Example~\ref{ex:x^2}
that $\hpolB(g)=0$ for $g(x)=x^2$ on $[0,1]$,
we obtain
$$\hpolB(f;[a_n,b_n])
\leqslant\hpolB(f|_{[a_n,b_n]})
=\hpolB(g)=0.$$
This completes the proof.
\end{proof}

\subsection{Bowen polynomial entropy and the non-wandering set}

A classical result for topological entropy is the following theorem.

\begin{thrm}\label{topNW}
 Let $f:X\to X$ be a continuous map on a compact metric space $X$. Then $h_{\mathrm{top}}(f)=h_{\mathrm{top}}(f|_{\NW(f)})$.
\end{thrm}

Along with the previous theorem, and having in mind the result we obtained for homeomorphisms of an interval in Proposition \ref{interval}, we may ask whether  Bowen polynomial entropy is indeed equal to zero under the condition that the non-wandering set is finite. The following theorem gives a positive answer, but as we will see, an analogous theorem to Theorem \ref{topNW} is not valid for Bowen polynomial entropy.

\begin{thrm} Let $(X,d)$ be a compact metric space and let $f:X\to X$ be a continuous map. If the non-wandering set $\NW(f)$ is finite, then
$$\hpolB(f;X)=0.$$
\end{thrm}

\begin{proof}
Let $\NW(f)=\{p_1,\ldots,p_m\}$. If $f$ is a homeomorphism, then all points in the non-wandering set are periodic. However, if $f$ is merely continuous, then all non-wandering points are eventually periodic. The proof would be somewhat shorter under the stronger hypothesis of $f$ being a homeomorphism, but we will give the proof in the most general case. Recall that, for every $x\in X$, $\omega(x)\subseteq \NW(f)$. Since $X$ is compact, $\omega(x)$ is nonempty and
$$d(f^n(x),\NW(f))\to 0,\ n\to\infty.$$
Fix $\varepsilon>0$. We claim that there exists $\delta>0$, with $\delta<\varepsilon/4$, such that for every $x\in X$ there exist $N_x\geqslant 1$ and a periodic point $p_x\in\NW(f)$ such that for $j\geqslant0$:
\begin{equation}\label{eq:1}
d(f^{N_x+j}(x),f^j(p_x))<\delta.
\end{equation}
If $\NW(f)$ consists of a single point, the claim follows immediately, since that point is fixed. Otherwise, put
$$a:=\min\{d(p_i,p_j):i\neq j\}>0.$$
By continuity of $f$, choose $\delta>0$ sufficiently
small that
\[
\delta<\min\left\{\frac{a}{3},\frac{\varepsilon}{4}\right\}
\]
and
\begin{equation}\label{eq:2}
d(z,p_i)<\delta
\quad\Rightarrow \quad
d(f(z),f(p_i))<\frac{a}{3}
\end{equation}
for every $i=1,\ldots,m$.

Since $d(f^n(x),\NW(f))\to 0$, there exists $N\geqslant 1$ such that
$$f^{N+j}(x)\in\bigcup_{i=1}^m B(p_i,\delta)\qquad\text{for every }j\geqslant 0.$$
The balls are pairwise disjoint, so for each $j\geqslant 0$ there is a unique $q_j\in\NW(f)$ such that
$$d(f^{N+j}(x),q_j)<\delta.$$

Notice that $q_{j+1}=f(q_j)$. Namely,
$f(\NW(f))\subseteq\NW(f)$, and
$$d(f(q_j),q_{j+1})
\leqslant d(f(q_j),f^{N+j+1}(x))+d(f^{N+j+1}(x),q_{j+1})<\frac{a}{3}+\delta<a.$$
Since the distance between distinct points in $\NW(f)$ is at least $a$, we obtain $q_{j+1}=f(q_j)$. Consequently, $q_j=f^j(q_0)$, so we have, for $j\geqslant0$:

$$d(f^{N+j}(x),f^j(q_0))<\delta$$
Since $\NW(f)$ is finite and forward invariant, $q_0$ is eventually periodic. Therefore there exists $r\geqslant 0$ such that $p_x:=f^r(q_0)$ is periodic. Taking $N_x:=N+r$ establishes \eqref{eq:1}.

Let $P$ denote the finite set of periodic points contained in $\NW(f)$. For every $N\geqslant 1$ and $p\in P$, define
$$Z_{N,p}:=\left\{x\in X:d(f^{N+j}(x),f^j(p))<\delta\text{ for every }j\geqslant 0\right\}.$$
Using \eqref{eq:1}, we conclude that:
\begin{equation}\label{eq:3}
X=\bigcup_{N=1}^{\infty}\bigcup_{p\in P}Z_{N,p}.
\end{equation}

In what follows, we consider only nonempty sets
$Z_{N,p}$. If we prove that $\hpolB(f;Z_{N,p},\varepsilon)=0$, for an arbitrary $\varepsilon>0$, then using countable stability and \eqref{eq:3} we get:
$$\hpolB(f;X,\varepsilon)=
\sup_{\substack{N\geqslant 1,\ p\in P\\
Z_{N,p}\neq\emptyset}}
\hpolB(f;Z_{N,p},\varepsilon)=0$$
As $\varepsilon>0$ was arbitrary, it follows that $\hpolB(f)=0$.

Our next goal is to show that each $Z_{N,p}$ can be covered by a number of Bowen balls of radius $\varepsilon$ that is independent of their length. Fix $N\geqslant 1$ and $p\in P$. For any $x,y\in Z_{N,p}$ and every $j\geqslant N$, we have
$$d(f^j(x),f^j(y))
\leqslant d(f^j(x),f^{j-N}(p))+d(f^{j-N}(p),f^j(y))
<2\delta<\frac{\varepsilon}{2}.$$
Since $X$ is compact, the subset $Z_{N,p}$ is totally bounded with respect to the metric $d_N(x,y)=\max\limits_{0\leqslant j<N}d(f^j(x),f^j(y))$. Hence there exist finitely many points
$x_1,\ldots,x_M\in Z_{N,p}$ such that
$$Z_{N,p}\subseteq\bigcup_{i=1}^M B_N(x_i,\varepsilon/2).$$
Combining the last two estimates, we obtain, for every $n\geqslant N$:
\begin{equation}\label{eq:4}
Z_{N,p}\subseteq\bigcup_{i=1}^M B_n(x_i,\varepsilon).
\end{equation}
In particular, the number $M$ in \eqref{eq:4} does not depend on $n$ (it does depend on $\varepsilon$).

Let $s>0$ and $L\geqslant2$. For every $n\geqslant\max\{L,N\}$, we have 
$$\mathcal M_{\mathrm{pol}}(f,Z_{N,p};s,L,\varepsilon)\leqslant M n^{-s}.$$
Letting $n\to\infty$, we obtain
$$\mathcal M_{\mathrm{pol}}(f,Z_{N,p};s,L,\varepsilon)=0.$$
Since $L$ was arbitrary, $\mathcal M_{\mathrm{pol}}(f,Z_{N,p};s,\varepsilon)=0$, for every $s>0$. Hence
$$\hpolB(f;Z_{N,p},\varepsilon)=0.$$

\end{proof}

\begin{prop}
There exists a homeomorphism $f$ of the closed annulus
such that
$$\hpolB(f)>\hpolB(f;\NW(f))=0.$$
\end{prop}

\begin{proof}
Let
$$X:=\overline{\mathbb R}\times\mathbb S^1,$$
where $\overline{\mathbb R}=\mathbb R\cup\{-\infty,+\infty\}$ is the two-point compactification of $\mathbb R$ and $\mathbb S^1=\mathbb R/\mathbb Z$. Thus $X$ is homeomorphic to the closed annulus. We equip $X$ with the product metric
$$d((t,\theta),(u,\varphi))
:=\max\{d_{\overline{\mathbb R}}(t,u),
\|\theta-\varphi\|_{\mathbb S^1}\},$$
where $d_{\overline{\mathbb R}}$ is any metric compatible
with the topology of $\overline{\mathbb R}$ and
$\|\cdot\|_{\mathbb S^1}$ denotes the distance to the nearest
integer.
  
Define a continuous, $1$-periodic function
$\rho:\mathbb R\to[0,1/4]$ by
$$
\rho(t):=
\begin{cases}
t, & 0\leqslant t\leqslant 1/4,\\
1/2-t, & 1/4\leqslant t\leqslant 1/2,\\
0, & 1/2\leqslant t\leqslant 1,
\end{cases}
$$
and extend it periodically.

For $t\in\mathbb R$, define
$$f(t,\theta):=\left(t+1,\,\theta+\frac{\rho(t)}{\sqrt{1+|t|}}\pmod 1\right),$$
and put
$$f(\pm\infty,\theta):=(\pm\infty,\theta).$$
Since $\rho$ is bounded and
$(1+|t|)^{-1/2}\to0$ as $t\to\pm\infty$,
the map $f$ is a homeomorphism of $X$.

Every interior point is wandering, because its first coordinate increases by one under each iteration. Both boundary circles consist of fixed points. Hence
$$\NW(f)=\{-\infty,+\infty\}\times\mathbb S^1.$$
Since $f|_{\NW(f)}$ is the identity,
$$\hpolB(f;\NW(f))=0.$$

We will now prove that $\hpolB(f)\geqslant1/2$.

Let $I:=[0,1/4]$, $K:=I\times\{0\}$ and let $\mu$ be the normalised Lebesgue measure on $K$. For $t\in I$ we have  $f^n(t,\theta)=(t+n,\theta+W_n(t)\pmod 1)$, where, using the periodicity of $\rho$, $W_n$ is given by:

$$W_n(t):=\sum_{j=0}^{n-1}\frac{\rho(t+j)}{\sqrt{1+t+j}}=t\sum_{j=0}^{n-1}\frac1{\sqrt{1+t+j}}.$$
Differentiating, we obtain
$$W_n'(t)
=\sum_{j=0}^{n-1}
\frac{1}{\sqrt{1+t+j}}
\left(1-\frac{t}{2(1+t+j)}\right)\\
\geqslant\frac{7}{8}
\sum_{j=0}^{n-1}\frac1{\sqrt{1+t+j}}\geqslant\frac78\frac{n}{\sqrt{n+1}}\geqslant c\sqrt n,$$
where $c:=7/(8\sqrt2)>0$. Here we used the fact that, for $t\in[0,1/4]$,
$\dfrac{t}{2(1+t+j)}\leqslant
\dfrac{t}{2}\leqslant\dfrac{1}{8}$.
Therefore, for all $t,u\in I$,
\begin{equation}\label{eq:W}
|W_n(t)-W_n(u)|
\geqslant c\sqrt n\,|t-u|.
\end{equation}

Fix $0<\varepsilon<1/8$. We claim that there exists $C_\varepsilon>0$ such that
\begin{equation}\label{eq:ocena}
\mu(B_n(z,\varepsilon)\cap K)\leqslant\frac{C_\varepsilon}{\sqrt n},
\end{equation}
for every $z\in X$ and every $n\geqslant2$.

Indeed, take any $x=(t,0),y=(u,0)\in B_n(z,\varepsilon)\cap K$. Then $d_n(x,y)<2\varepsilon$. We can conclude that $W_k(t)-W_k(u)$ is at a distance less than $2\varepsilon$ from some integer, for every $0\leqslant k\leqslant n-1$. However, we cannot yet conclude that $|W_k(t)-W_k(u)|<2\varepsilon$. Set $D_k:=W_k(t)-W_k(u)$, for $0\leqslant k\leqslant n-1$. Then:
$$|D_{k+1}-D_k|=|(W_{k+1}(t)-W_{k}(t))-(W_{k+1}(u)-W_{k}(u))|=\left|\frac{\rho(t+k)}{\sqrt{1+t+k}}-\frac{\rho(u+k)}{\sqrt{1+u+k}}\right|\leqslant\frac{1}{4},$$
because $\rho(t)\leqslant\dfrac{1}{4}$. Furthermore, note that $D_0=0-0=0$. Since $0<\varepsilon<1/8$, we have $4\varepsilon+\frac{1}{4}<1$. Thus, the sequence $(D_k)$ cannot pass from the
$2\varepsilon$-neighbourhood of one integer to
that of another. We can now conclude that indeed:
$$|D_k|=|W_k(t)-W_k(u)|<2\varepsilon,$$
for $0\leqslant k\leqslant n-1$. In particular,
$$|W_{n-1}(t)-W_{n-1}(u)|<2\varepsilon.$$
By \eqref{eq:W}, we obtain:
$$|t-u|\leqslant\frac{2\varepsilon}{c\sqrt{n-1}}.$$
Finally, the set $B_n(z,\varepsilon)\cap K$ has $\mu$-measure (remember that $4$ is the normalising factor) at most
$$4\cdot\frac{2\varepsilon}{c\sqrt{n-1}}\leqslant\frac{C_\varepsilon}{\sqrt n},$$
which proves \eqref{eq:ocena}.

Now let $0<s<1/2$ and consider any countable covering
$$K\subseteq\bigcup_i B_{n_i}(z_i,\varepsilon),$$
where $n_i\geqslant N\geqslant2$. Using \eqref{eq:ocena}, we obtain:
$$1=\mu(K)\leqslant\sum_i\mu(B_{n_i}(z_i,\varepsilon)\cap K)\leqslant C_\varepsilon\sum\limits_i n_i^{-1/2}.$$
We get that $\sum\limits_i n_i^{-1/2} \geqslant {C_\varepsilon}^{-1}$. Therefore,
$$
\sum_i n_i^{-s}
=\sum_i n_i^{1/2-s}n_i^{-1/2}\geqslant N^{1/2-s}\sum_i n_i^{-1/2}\geqslant N^{1/2-s}C_\varepsilon^{-1}.
$$
Since $s<1/2$, the right-hand side tends to infinity as $N\to\infty$, so $\mathcal M_{\mathrm{pol}}(f,K;s,\varepsilon)=+\infty$. From the definition of Bowen polynomial entropy we conclude that $\hpolB(f;K)\geqslant\frac{1}{2}$, and then clearly
$$\hpolB(f;X)\geqslant\frac{1}{2}.$$

\end{proof}

\section{Equality of Bowen and upper capacity polynomial entropy}
As we have seen, even for homeomorphisms of a compact invariant set $X$, the equality between $\hpolB(f)$ and $\hpoluc(f)$ need not hold. Therefore, it is natural to ask under which conditions the equality holds.

\begin{lem}\label{pol-mass}
Let $(X,d)$ be a compact metric space and let $f:X\to X$ be a continuous map. Let $s>0$ and $\varepsilon>0$. Suppose that there exist a Borel probability measure $\mu$ on $X$, a constant $C>0$, and an integer $N_0\geqslant 1$ such that
$$\mu(B_n(x,\varepsilon))
\leqslant Cn^{-s},$$
for every $x\in X$ and every $n\geqslant N_0$. Then
$$\hpolB(f,\varepsilon)\geqslant s.$$
\end{lem}

\begin{proof}
Fix $N\geqslant\max\{N_0,2\}$ and consider an arbitrary countable covering
$$X\subseteq\bigcup_{i=1}^{\infty}B_{n_i}(x_i,\varepsilon),$$ 
for $n_i\geqslant N$. Since $\mu$ is a probability measure, countable subadditivity of the measure $\mu$ implies that
$$1=\mu(X)\leqslant\sum_{i=1}^{\infty}\mu(B_{n_i}(x_i,\varepsilon)).$$
Applying the assumed estimate to each Bowen ball, we obtain:
$$1\leqslant C\sum_{i=1}^{\infty}n_i^{-s}.$$
Therefore:
$$\sum_{i=1}^{\infty}n_i^{-s}\geqslant \frac{1}{C}.$$
Since this inequality holds for every admissible covering, taking the infimum,  we obtain:
$$\mathcal M_{\mathrm{pol}}(f,X;s,N,\varepsilon)\geqslant \frac{1}{C}.$$
Letting $N\to\infty$, we conclude that $\mathcal M_{\mathrm{pol}}(f,X;s,\varepsilon)\geqslant \frac{1}{C}>0$, which implies that $\hpolB(f,\varepsilon)\geqslant s$.
\end{proof}

\begin{prop}\label{uslov mera}
Let $(X,d)$ be a compact metric space and let $f:X\to X$ be a continuous map. Suppose that $0<\hpoluc(f)=h<+\infty$. Then
$$\hpolB(f)=\hpoluc(f)$$
if and only if, for every $s\in (0,h)$, there exist $\varepsilon_s>0$, a Borel probability measure $\mu_s$ on $X$, a constant $C_s>0$ and $N_s\in\mathbb{N}$ such that
$$\mu_s(B_n(x,\varepsilon_s))\leqslant C_s n^{-s},$$
for every $x\in X$ and every $n\geqslant N_s$.
\end{prop}

\begin{proof}
Suppose first that $\hpolB(f)=\hpoluc(f)=h$. Fix $s\in(0,h)$. By Proposition 4.1 in \cite{LZ}, the Bowen polynomial entropy coincides with its weighted version (for more details see \cite{LZ}).
Therefore $h_{\mathrm{pol}}^W(f)=h>s$. It follows that there exist $\varepsilon_s>0$ and $N_s\in\mathbb N$ such that $c_s:=\mathcal W_{\mathrm{pol}}(X,f,s,N_s,\varepsilon_s)>0$. Here $\mathcal W_{\mathrm{pol}}$ denotes the weighted
covering quantity defined in \cite{LZ}. Applying the dynamical Frostman lemma (see Lemma 4.2 in \cite{LZ}), we obtain a Borel probability measure $\mu_s$ on $X$ such that:
$$\mu_s(B_n(x,\varepsilon_s))\leqslant\frac{1}{c_s}n^{-s},$$
for every $x\in X$ and $n\geqslant N_s$. We conclude that the required condition holds for $C_s:=c_s^{-1}$.

Conversely, suppose that the stated measure condition holds for every $s\in(0,h)$. Recall that for every continuous map on a compact metric space we have the following inequality:
$$\hpolB(f)\leqslant \hpoluc(f),$$
so we immediately obtain $\hpolB(f)\leqslant h$. 

Let us prove the other inequality. Fix an arbitrary real number $0<s<h$. By the hypothesis, there exist
$\varepsilon_s>0$, a Borel probability measure $\mu_s$, a constant $C_s>0$ and an integer $N_s$ such that
$$\mu_s(B_n(x,\varepsilon_s))\leqslant C_s n^{-s},$$
for every $x\in X$ and every $n\geqslant N_s$. By Lemma \ref{pol-mass}, we have
$$\hpolB(f,\varepsilon_s)\geqslant s.$$
By the definition of Bowen polynomial entropy,
we obtain:
$$\hpolB(f)\geqslant \hpolB(f,\varepsilon_s)\geqslant s.$$
Since $s\in(0,h)$ was arbitrary, we obtain $\hpolB(f)\geqslant h$, and hence:
$$\hpolB(f)=\hpoluc(f).$$
\end{proof}

We will now provide a concrete example of a dynamical system that satisfies the measure condition from the previous proposition.

\begin{ex}
Let $f:\mathbb{T}^2\to\mathbb{T}^2$, $f(x,y):=(x+y\,\mathrm{mod}\,1,y)$. We take the maximum metric on the torus:
$$d((x,y),(x',y')):=
\max\left\{
\|x-x'\|_{\mathbb S^1},
\|y-y'\|_{\mathbb S^1}
\right\}.$$
For $n\geqslant2$, we want to estimate the Lebesgue measure of the Bowen ball $B_n(\mathbf{a},\varepsilon)$. Let $\mathbf{a}=(x,y)$ and suppose $\mathbf{a}'=(x',y')\in B_n(\mathbf{a},\varepsilon)$. Setting $u:=x'-x$ and  $v:=y'-y$, we have $\mathbf{a}'=(x+u,y+v)$. Since
$$f^k(x,y)=(x+ky,y),\quad f^k(x+u,y+v)=(x+u+k(y+v),y+v),$$ we have  $d_n(\mathbf{a},\mathbf{a}')<\varepsilon$ if and only if
$$\min_{m\in\mathbb{Z}}|u+kv-m|<\varepsilon,\quad\min_{m\in\mathbb{Z}}|v-m|<\varepsilon,\quad \mbox{for all}\;k\in\{0,\ldots,n-1\}.$$ Let $0<\varepsilon<1/4$. Choose $l_0,m_k\in\mathbb{Z}$ such that
\begin{equation}\label{eq:<eps}
|u+kv-m_k|<\varepsilon,\quad |v-l_0|<\varepsilon,\quad k\in\{0,\ldots,n-1\}.
\end{equation}
Note that, since $\varepsilon<1/2$, these choices are unique.
Setting $v_0:=v-l_0$, we obtain 
$$
|v_0|=\min_{m\in\mathbb{Z}}|v-m|.
$$
From
$$\begin{aligned}
&|v-(m_{k+1}-m_k)|=|u+(k+1)v-m_{k+1}-(u+kv-m_{k})|\leqslant \\
& |u+(k+1)v-m_{k+1}|+|u+kv-m_{k}|<2\varepsilon<1/2,\end{aligned}$$ we conclude that $m_{k+1}-m_k=l_0$
for $k=0,\ldots,n-2$, i.e.,
$$m_k=m_0+kl_0.$$ It follows from~(\ref{eq:<eps}) that:
$$|u+kv-m_0-kl_0|=|u+kv-m_k|<\varepsilon$$ and so
\begin{equation}\label{eq:aux}
|u-m_0+kv_0|<\varepsilon,\quad k\in\{0,\ldots,n-1\}.
\end{equation}
Taking $k=0$ and $k=n-1$ in~(\ref{eq:aux}), we have:
$$|u-m_0|<\varepsilon,\quad|u-m_0+(n-1)v_0|<\varepsilon,$$ and therefore
$$|(n-1)v_0|=|u-m_0+(n-1)v_0-(u-m_0)|<2\varepsilon,$$ which implies
$$|v_0|<\frac{2\varepsilon}{n-1}.$$
Since the coordinates are taken modulo $1$, we have $\mathbf{a}'=\mathbf{a}+(u-m_0,v_0)$.
Consequently, for every $n\geqslant 2$, the Bowen ball
$B_n(\mathbf{a},\varepsilon)$ is contained in the set
$$D:=\left\{\mathbf{a}+(u,v)\ \bigg|\ 
|u|<\varepsilon,\quad |v|<\frac{2\varepsilon}{n-1}
\right\}.$$ 
Therefore, for every $n\geqslant 2$, we have
$$
\mu(B_n(\mathbf{a},\varepsilon))
\leqslant \mu(D)
\leqslant \frac{8\varepsilon^2}{n-1}
\leqslant \frac{16\varepsilon^2}{n},$$
where $\mu$ is the Lebesgue probability measure on
$\mathbb{T}^2$.

We have $\hpoluc(f)=1$, (see Proposition 8 in \cite{DKP}). For every $s\in(0,1)$ we have
$$\frac1n\leqslant n^{-s},$$ so we can apply Proposition~\ref{uslov mera}, taking  any $\varepsilon_s \in (0,1/4)$ and $C_s:=16\varepsilon_s^2$, $N_s:=2$. We obtain
$$\hpolB(f)=\hpoluc(f)=1.$$

\end{ex}

\section{Flexibility of Bowen and upper capacity
polynomial entropies}

As we have seen in the previous sections, Bowen and upper capacity polynomial entropies need not coincide, even for homeomorphisms of compact metric spaces. It is therefore natural to ask to what
extent their values can differ. In this section, we establish a connection between polynomial entropies and two classical notions of fractal dimension: the Hausdorff dimension and the upper box-counting dimension. Our construction is motivated by the computation of polynomial entropies for integrable Hamiltonian systems in action-angle coordinates (see Proposition 2.6 in \cite{M1}).

We first recall the definitions of these two
dimensions. Let $A$ be a nonempty bounded subset of $\mathbb{R}$. For $s>0$ and $\delta>0$, put
$$\mathcal{H}_{\delta}^{s}(A):=
    \inf\left\{
        \sum_{i=1}^{\infty}
        (\operatorname{diam} U_i)^s\mid 
        A\subseteq\bigcup_{i=1}^{\infty}U_i,
        \ \operatorname{diam}U_i\leqslant\delta
    \right\}.$$
The $s$-dimensional Hausdorff measure of $A$ is
defined by
$$\mathcal{H}^{s}(A):=
    \lim_{\delta\to 0^+}
    \mathcal{H}_{\delta}^{s}(A).$$
The Hausdorff dimension of $A$ is given by
$$\dim_H A:=\inf\{s>0:\mathcal{H}^{s}(A)=0\}.$$
In particular,
$$\mathcal{H}^{s}(A)=
    \begin{cases}
        +\infty, & 0<s<\dim_H A,\\
        0, & s>\dim_H A.
    \end{cases}$$

For $r>0$, let $N(A,r)$ denote the minimal number
of open balls of radius $r$, with centres in $A$,
needed to cover $A$. The upper box-counting
dimension of $A$ is defined by
$$\overline{\dim}_B A:=
    \limsup_{r\to 0^+}
    \frac{\log N(A,r)}{-\log r}.$$

Recall that for every nonempty bounded subset
$A\subseteq\mathbb{R}$,
$$0\leqslant\dim_H A\leqslant\overline{\dim}_B A\leqslant 1.$$

The difference between these two notions of
dimension resembles the difference between Bowen
and upper capacity polynomial entropy. While
the upper box-counting dimension is defined using
coverings by sets of a prescribed size, the
Hausdorff dimension allows the sizes of the sets
in a covering to vary. Similarly, in the
definition of upper capacity polynomial entropy,
all Bowen balls have the same length, whereas
in the definition of Bowen polynomial entropy
their lengths may vary.

The following construction makes this analogy
precise.

Let $A\subseteq[0,1]$ be a nonempty compact set.
Consider the compact metric space
$$X_A:=A\times\mathbb{S}^1,$$
where $\mathbb{S}^1=\mathbb{R}/\mathbb{Z}$,
equipped with the metric
$$d((x,\theta),(y,\varphi)):=
    \max\{|x-y|,\|\theta-\varphi\|_{\mathbb{S}^1}\}.$$
Here $\|\cdot\|_{\mathbb{S}^1}$ denotes the
distance to the nearest integer.

Define the homeomorphism $f_A:X_A\to X_A$ by
$$f_A(x,\theta):=
    (x,\theta+x\mod 1).$$
Clearly, for every $k\geqslant 0$,
$$f_A^k(x,\theta)=(x,\theta+kx\mod 1).$$

We first establish two estimates for the Bowen
balls associated with $f_A$.

\begin{lem}\label{lem:bowen-balls-fractal}
Let $0<\varepsilon<1/3$, $n\geqslant 2$ and
$\mathbf{a}=(x,\theta)\in X_A$. Then
$$
B_A\left(x,\frac{\varepsilon}{2n}\right)
\times B_{\mathbb{S}^1}\left(\theta,\frac{\varepsilon}{2}\right)
\subseteq B_n(\mathbf{a},\varepsilon)
\subseteq
B_A\left(x,\frac{4\varepsilon}{n}\right)
\times B_{\mathbb{S}^1}(\theta,\varepsilon),
$$
where $B_A(x,r)$ denotes the open ball in $A$ with
respect to the usual metric.
\end{lem}

\begin{proof}
Suppose first that $\mathbf{a}'=(y,\varphi)\in X_A$
satisfies
$$|x-y|<\frac{\varepsilon}{2n},\qquad
\|\theta-\varphi\|_{\mathbb{S}^1}<\frac{\varepsilon}{2}.
$$
For every $0\leqslant k<n$, we have
$$\|(\theta+kx)-(\varphi+ky)\|_{\mathbb{S}^1}
\leqslant \|\theta-\varphi\|_{\mathbb{S}^1}
+\|k(x-y)\|_{\mathbb{S}^1}\leqslant \|\theta-\varphi\|_{\mathbb{S}^1}+k|x-y|\\
<\frac{\varepsilon}{2}+\frac{k\varepsilon}{2n}<\varepsilon.
$$
Since also $|x-y|<\varepsilon$, we conclude that
$$
d_n(\mathbf{a},\mathbf{a}')<\varepsilon,
$$
which proves the first inclusion.

To prove the second inclusion, suppose that
$\mathbf{a}'=(y,\varphi)\in B_n(\mathbf{a},\varepsilon)$.
In particular,
$$
|x-y|<\varepsilon,\qquad
\|\theta-\varphi\|_{\mathbb{S}^1}<\varepsilon.
$$
Put $u:=y-x$ and let $\alpha\in(-\varepsilon,\varepsilon)$
be the representative of $\varphi-\theta$ modulo $\mathbb{Z}$.

Since $\mathbf{a}'\in B_n(\mathbf{a},\varepsilon)$,
we have $\|\alpha+ku\|_{\mathbb{S}^1}<\varepsilon$
for every $0\leqslant k<n$. Hence, for each such $k$,
there exists an integer $m_k$ such that
$$
|\alpha+ku-m_k|<\varepsilon.
$$
Notice that $m_0=0$. Moreover, for every $0\leqslant k<n-1$,
$$|m_{k+1}-m_k|\leqslant |\alpha+(k+1)u-m_{k+1}|+|\alpha+ku-m_k|+|u|<3\varepsilon<1.$$
Since $m_{k+1}-m_k$ is an integer, we obtain $m_{k+1}=m_k$.
Consequently, $m_k=0$ for every $0\leqslant k<n$, and hence
$|\alpha+ku|<\varepsilon$.
Taking $k=n-1$, we obtain
$$(n-1)|u|\leqslant |\alpha+(n-1)u|+|\alpha|<2\varepsilon.
$$
Therefore, since $n\geqslant 2$,
$$
|x-y|<\frac{2\varepsilon}{n-1}\leqslant\frac{4\varepsilon}{n}.
$$
This proves the second inclusion.
\end{proof}

\begin{thrm}\label{thm:entropy-fractal-dimensions}
Let $A\subseteq[0,1]$ be a nonempty compact set
and let $f_A:X_A\to X_A$ be the homeomorphism
defined above. Then
\[
    \hpolB(f_A)=\dim_H A
\]
and
\[
    \hpoluc(f_A)
    =\overline{\dim}_B A.
\]
\end{thrm}

\begin{proof}
Throughout the proof, fix
$\varepsilon\in(0,1/3)$.

\medskip
\noindent
\textit{Upper capacity polynomial entropy.}

Let $n\geqslant 2$ and $K_\varepsilon$ denote the minimal number
of open balls of radius $\varepsilon/2$ needed
to cover $\mathbb{S}^1$. By the first inclusion in
Lemma~\ref{lem:bowen-balls-fractal}, a covering
of $A$ by balls of radius $\varepsilon/(2n)$,
together with a covering of $\mathbb{S}^1$ by
$K_\varepsilon$ balls of radius $\varepsilon/2$,
gives rise to a covering of $X_A$ by Bowen balls
of length $n$ and radius $\varepsilon$. Thus,
$$ \mathrm{span}(n,\varepsilon;X_A)
    \leqslant
    K_\varepsilon\cdot
    N\left(A,\frac{\varepsilon}{2n}\right).$$

On the other hand, by the second inclusion in
Lemma~\ref{lem:bowen-balls-fractal}, the projection
of every Bowen ball of length $n$ and radius
$\varepsilon$ onto the first coordinate is
contained in a ball in $A$ of radius
$4\varepsilon/n$. Consequently,
$$
    N\left(A,\frac{4\varepsilon}{n}\right)
    \leqslant
    \mathrm{span}(n,\varepsilon;X_A).$$
Combining these two estimates, we obtain
$$
    N\left(A,\frac{4\varepsilon}{n}\right)
    \leqslant
    \mathrm{span}(n,\varepsilon;X_A)
    \leqslant
    K_\varepsilon\cdot
    N\left(A,\frac{\varepsilon}{2n}\right).$$
Notice that for every constant $c>0$,
\[
    \limsup_{n\to\infty}
    \frac{\log N(A,c/n)}{\log n}
    =
    \overline{\dim}_B A.
\]
Indeed, this follows from the monotonicity of
$N(A,r)$ with respect to $r$ and the fact that
\[
    \frac{-\log(c/n)}{\log n}\longrightarrow 1.
\]
More precisely, for
$c/(n+1)\leqslant r\leqslant c/n$, we have
\[
    N(A,c/n)\leqslant N(A,r)\leqslant N(A,c/(n+1)),
\]
and
\[
    \log(n/c)\leqslant-\log r
    \leqslant\log((n+1)/c).
\]
These inequalities give the desired equality.

Since $K_\varepsilon$ does not depend on $n$,
we conclude that
\[
    \limsup_{n\to\infty}
    \frac{
        \log\mathrm{span}(n,\varepsilon;X_A)
    }{\log n}
    =
    \overline{\dim}_B A.
\]
Letting $\varepsilon\to 0^+$, we obtain
\[
    \hpoluc(f_A)
    =
    \overline{\dim}_B A.
\]

\medskip
\noindent
\textit{Bowen polynomial entropy.}

Let $\pi:X_A\to A$ be the projection onto the
first coordinate. We first prove that
\[
    \hpolB(f_A,\varepsilon)
    \geqslant\dim_H A.
\]

If $\dim_H A=0$, there is nothing to prove.
Otherwise, fix $0<s<\dim_H A$ and $N\geqslant 2$.
Consider an arbitrary finite or countable
covering
\[
    X_A\subseteq
    \bigcup_i B_{n_i}(z_i,\varepsilon),
    \qquad n_i\geqslant N.
\]

By Lemma~\ref{lem:bowen-balls-fractal}, we have
\[
    \operatorname{diam}
    \pi(B_{n_i}(z_i,\varepsilon))
    \leqslant
    \frac{8\varepsilon}{n_i}
    \leqslant
    \frac{8\varepsilon}{N}.
\]
Since the projections of these Bowen balls
cover $A$, it follows from the definition of
$\mathcal{H}^s_\delta(A)$ that
$$   \mathcal{H}^s_{8\varepsilon/N}(A)
    \leqslant
    \sum_i
    \left(\frac{8\varepsilon}{n_i}\right)^s=
    (8\varepsilon)^s\sum_i n_i^{-s}.
$$

Taking the infimum over all admissible coverings
of $X_A$, we obtain
\[
   \mathcal M_{\mathrm{pol}}(f_A,X_A;s,N,\varepsilon)
    \geqslant
    (8\varepsilon)^{-s}
    \mathcal{H}^s_{8\varepsilon/N}(A).
\]
Letting $N\to\infty$, we conclude that
\[
   \mathcal M_{\mathrm{pol}}(f_A,X_A;s,\varepsilon)
    \geqslant
    (8\varepsilon)^{-s}\mathcal{H}^s(A).
\]

Since $s<\dim_H A$, we have
$\mathcal{H}^s(A)=+\infty$. Hence $
   \mathcal M_{\mathrm{pol}}(f_A,X_A;s,\varepsilon)
    =+\infty,
$
which implies that $\hpolB(f_A,\varepsilon)
    \geqslant s.$ As $s<\dim_H A$ was arbitrary, we obtain
\[
   \hpolB(f_A,\varepsilon)
    \geqslant\dim_H A.
\]

We now prove the reverse inequality. Fix
$s>\dim_H A$, $N\geqslant 2$ and $\eta>0$.
Since $\mathcal{H}^s(A)=0$, there exists a
countable covering
\[
    A\subseteq\bigcup_j U_j,
\]
where each $U_j$ meets $A$, together with
positive numbers $\delta_j$ satisfying
\[
    \operatorname{diam}U_j
    \leqslant\delta_j
    \leqslant\frac{\varepsilon}{4N}
\quad\textrm{  and  }\quad
    \sum_j\delta_j^s<\eta.
\]
The numbers $\delta_j$ are chosen to be strictly
positive in order to include the case when some
of the sets $U_j$ are singletons.

For every $j$, choose $a_j\in U_j\cap A$ and put
 $$n_j:=
    \left\lfloor
        \frac{\varepsilon}{4\delta_j}
    \right\rfloor.$$
Since $\varepsilon/(4\delta_j)\geqslant N\geqslant 2$,
we have
\[
    n_j\geqslant N,
    \qquad
    n_j\geqslant\frac{\varepsilon}{8\delta_j},
    \qquad
    \delta_j\leqslant\frac{\varepsilon}{4n_j}.
\]
Choose points
$\theta_1,\ldots,\theta_{K_\varepsilon}
\in\mathbb{S}^1$ such that
\[
    \mathbb{S}^1
    =
    \bigcup_{l=1}^{K_\varepsilon}
    B_{\mathbb{S}^1}
    \left(\theta_l,\frac{\varepsilon}{2}\right).
\]
We claim that
\[
    X_A\subseteq
    \bigcup_j
    \bigcup_{l=1}^{K_\varepsilon}
    B_{n_j}((a_j,\theta_l),\varepsilon).
\]
Indeed, let $(x,\theta)\in X_A$. Choose $j$
such that $x\in U_j$ and $l$ such that
\[
    \|\theta-\theta_l\|_{\mathbb{S}^1}
    <\frac{\varepsilon}{2}.
\]
Since
\[
    |x-a_j|
    \leqslant\operatorname{diam}U_j
    \leqslant\delta_j
    \leqslant\frac{\varepsilon}{4n_j}
    <\frac{\varepsilon}{2n_j},
\]
the first inclusion in
Lemma~\ref{lem:bowen-balls-fractal} implies that $(x,\theta)
    \in B_{n_j}((a_j,\theta_l),\varepsilon).$ This proves the claim. Consequently,
$$
    \mathcal M_{\mathrm{pol}}(f_A,X_A;s,N,\varepsilon)
    \leqslant
    K_\varepsilon\sum_j n_j^{-s}\leqslant
    K_\varepsilon
    \left(\frac{8}{\varepsilon}\right)^s
    \sum_j\delta_j^s<
    K_\varepsilon
    \left(\frac{8}{\varepsilon}\right)^s\eta.
$$
Since $\eta>0$ was arbitrary, we conclude that $\mathcal M_{\mathrm{pol}}(f_A,X_A;s,N,\varepsilon)
    =0.$
As this holds for every $N\geqslant 2$, we obtain $\mathcal M_{\mathrm{pol}}(f_A,X_A;s,\varepsilon)=0,$ and consequently,
\[
    \hpolB(f_A,\varepsilon)
    \leqslant s.
\]
Since $s>\dim_H A$ was arbitrary, we conclude
that $\hpolB(f_A,\varepsilon)
    \leqslant\dim_H A.$ Combining the two inequalities, we obtain
\[
    \hpolB(f_A,\varepsilon)
    =\dim_H A.
\]
Finally, letting $\varepsilon\to 0^+$, we obtain
\[
    \hpolB(f_A)=\dim_H A.
\]
\end{proof}

\begin{remark}
In fact, the proof of
Theorem~\ref{thm:entropy-fractal-dimensions}
shows that for every $\varepsilon\in(0,1/3)$,
\[
    \hpolB(f_A,\varepsilon)
    =\dim_H A
\]
and
\[
    \limsup_{n\to\infty}
    \frac{
        \log\mathrm{span}(n,\varepsilon;X_A)
    }{\log n}
    =
    \overline{\dim}_B A.
\]
Thus, in this particular construction, the
corresponding dimensions are already recovered
at any sufficiently small fixed scale.
\end{remark}

Theorem~\ref{thm:entropy-fractal-dimensions}
reduces the problem of prescribing the values
of Bowen and upper capacity polynomial entropies
to that of prescribing the Hausdorff and upper
box-counting dimensions of a compact subset
of the unit interval. By a result of Mitchell and Olsen (see Theorem 1.1 and Remark 1.2 in \cite{MO}), for every pair of real numbers
$0\leqslant a\leqslant b\leqslant 1$, there exists a nonempty
compact set $A\subseteq[0,1]$ such that
\[
    \dim_H A=a,
    \qquad
    \overline{\dim}_B A=b.
\]

Combining this result with Theorem~\ref{thm:entropy-fractal-dimensions}, we obtain the following flexibility theorem.

\begin{thrm}\label{thm:flexibility}
For every pair of real numbers
$0\leqslant a\leqslant b\leqslant 1$, there exist a compact
metric space $X$ and a homeomorphism $f:X\to X$
such that
\[
    \hpolB(f)=a,
    \qquad
    \hpoluc(f)=b.
\]
Moreover, the homeomorphism $f$ can be chosen
so that
\[
    \NW(f)=X.
\]
\end{thrm}

\begin{proof}
By the aforementioned results in \cite{MO},
there exists a nonempty compact set
$A\subseteq[0,1]$ such that
\[
    \dim_H A=a,
    \qquad
    \overline{\dim}_B A=b.
\]

Consider the homeomorphism $f_A:X_A\to X_A$,
where $X_A=A\times\mathbb{S}^1$ and
$$f_A(x,\theta):=(x,\theta+x\mod 1).$$
By Theorem~\ref{thm:entropy-fractal-dimensions},
we have
   $$ \hpolB(f_A)=\dim_H A=a$$
and
$$    \hpoluc(f_A)
    =\overline{\dim}_B A=b.$$

Finally, for every $x\in A$, the set
$\{x\}\times\mathbb{S}^1$ is $f_A$-invariant
and the restriction of $f_A$ to this set
is a rotation of the circle. Since every
point of the circle is recurrent under a rotation,
every point of $X_A$ is recurrent.
Consequently, $\NW(f_A)=X_A$.
\end{proof}

\begin{remark}
The construction in
Theorem~\ref{thm:entropy-fractal-dimensions}
also illustrates the failure of countable stability
of the upper capacity polynomial entropy, even
for countable unions of compact invariant sets. Indeed, consider the countable compact set
$$D:=\{0\}\cup
    \left\{\frac{1}{n}:n\in\mathbb{N}\right\}.$$
It is well known (see \cite{F}) that
\[
    \dim_H D=0,
    \qquad
    \overline{\dim}_B D=\frac12.
\]
By Theorem~\ref{thm:entropy-fractal-dimensions},
we have
\[
    \hpolB(f_D)=0,
    \qquad
    \hpoluc(f_D)=\frac12.
\]
On the other hand,
\[
    X_D=
    \bigcup_{x\in D}
    \bigl(\{x\}\times\mathbb{S}^1\bigr)
\]
is a countable union of compact invariant sets.
Since the restriction of $f_D$ to each of these
sets is an isometry, we have
\[
    \hpoluc
    (f_D;\{x\}\times\mathbb{S}^1)=0
\]
for every $x\in D$. Consequently,
\[
    \sup_{x\in D}
    \hpoluc
    (f_D;\{x\}\times\mathbb{S}^1)
    =0
    <\frac12
    =\hpoluc(f_D).
\]
Furthermore, since every element of $D$ is
rational, the homeomorphism $f_D$ is pointwise
periodic.
\end{remark}

\section{Bowen polynomial entropy of products}

For dynamical systems on compact metric spaces, topological entropy satisfies the product formula:   
$$h_{\mathrm{top}}(f\times g) =h_{\mathrm{top}}(f)+h_{\mathrm{top}}(g).$$
It is natural to ask whether an analogous
result is valid for Bowen polynomial entropy.
In this section, we establish lower and upper
bounds for the Bowen polynomial entropy of a
product. We also show that, in general, Bowen
polynomial entropy is not additive.

The connection with fractal dimensions established
in the previous section will be particularly useful
in constructing an example of two homeomorphisms
with zero Bowen polynomial entropy whose product
has positive Bowen polynomial entropy.

Throughout this section, metric spaces are compact, and products of metric spaces
are equipped with the maximum metric. Thus, if
$f:X\to X$ and $g:Y\to Y$ are continuous maps,
then
\[
    d_n^{f\times g}((x,y),(x',y'))
    =
    \max\{d_n^f(x,x'),d_n^g(y,y')\}.
\]
Consequently,
\begin{equation}\label{eq:product-bowen-balls}
    B_n^{f\times g}((x,y),\varepsilon)
    =
    B_n^f(x,\varepsilon)
    \times B_n^g(y,\varepsilon).
\end{equation}

We first establish an upper bound for the Bowen
polynomial entropy of a product. The result holds
for arbitrary nonempty subsets of the corresponding
phase spaces.

\begin{prop}\label{prop:product-upper}
Let $f:X\to X$ and $g:Y\to Y$ be continuous maps
of compact metric spaces, and let $E\subseteq X$
and $F\subseteq Y$ be nonempty subsets. Then
\[
    \hpolB(f\times g;E\times F)
    \leqslant
    \hpolB(f;E)
    +
    \hpoluc(g;F).
\]
\end{prop}

\begin{proof}
We may assume that the right-hand side is finite.
Fix $\varepsilon>0$ and let
\[
    s>\hpolB(f;E,\varepsilon),
    \qquad
    t>\hpoluc(g;F).
\]
Since
\[
    \limsup_{n\to\infty}
    \frac{\log\mathrm{span}(n,\varepsilon;F)}
         {\log n}
    \leqslant \hpoluc(g;F)<t,
\]
there exists a constant $C=C(\varepsilon,t)>0$
such that
\[
    \mathrm{span}(n,\varepsilon;F)
    \leqslant Cn^t
\]
for every $n\geqslant 1$. On the other hand, by the choice of $s$, we have
\[
   \mathcal M_{\mathrm{pol}}(f,E;s,\varepsilon)=0.
\]
Since $\mathcal M_{\mathrm{pol}}(f,E;s,N,\varepsilon)$
is nondecreasing in $N$, it follows that
\[
   \mathcal M_{\mathrm{pol}}(f,E;s,N,\varepsilon)=0,
\]
for every $N\geqslant 2$.

Fix $N\geqslant 2$ and $\eta>0$. There exists a finite
or countable covering
\[
    E\subseteq\bigcup_i B_{n_i}^f(x_i,\varepsilon),
    \qquad n_i\geqslant N,
\]
such that
\[
    \sum_i n_i^{-s}<\eta.
\]
For each $i$, choose a covering of $F$ by Bowen
balls of length $n_i$ and radius $\varepsilon$,
\[
    F\subseteq
    \bigcup_{j=1}^{m_i}
    B_{n_i}^g(y_{i,j},\varepsilon),
\]
where $m_i\leqslant Cn_i^t.$ By \eqref{eq:product-bowen-balls}, we obtain
\[
    E\times F
    \subseteq
    \bigcup_i\bigcup_{j=1}^{m_i}
    B_{n_i}^{f\times g}
    ((x_i,y_{i,j}),\varepsilon).
\]
Moreover,
$$\sum_i\sum_{j=1}^{m_i}n_i^{-(s+t)}
    =\sum_i m_i n_i^{-(s+t)}\leqslant
    C\sum_i n_i^t n_i^{-(s+t)}=
    C\sum_i n_i^{-s}
    <C\eta.$$
Since $\eta>0$ was arbitrary, we conclude that
$$\mathcal M_{\mathrm{pol}}
    (f\times g,E\times F;s+t,N,\varepsilon)=0.$$
As this holds for every $N\geqslant 2$, we obtain
\[
   \mathcal M_{\mathrm{pol}}
    (f\times g,E\times F;s+t,\varepsilon)=0,
\]
and hence
\[
    \hpolB
    (f\times g;E\times F,\varepsilon)
    \leqslant s+t.
\]
By the choice of $s$ and $t$, it follows that
\[
    \hpolB
    (f\times g;E\times F,\varepsilon)
    \leqslant
    \hpolB(f;E,\varepsilon)
    +
    \hpoluc(g;F).
\]
Finally, letting $\varepsilon\to 0^+$ completes
the proof.
\end{proof}

By interchanging the roles of $f$ and $g$, we
also obtain
\[
    \hpolB(f\times g;E\times F)
    \leqslant
    \hpoluc(f;E)
    +
    \hpolB(g;F).
\]
Consequently,
$$\hpolB(f\times g;E\times F)
    \leqslant
    \min\left\{
          \hpolB(f;E)
        +\hpoluc(g;F),
        \hpoluc(f;E)
        +\hpolB(g;F)
    \right\}.
    $$

We now turn to the lower bound. For this purpose,
we use the dynamical Frostman lemma, as we did
in Section~3.

\begin{prop}\label{prop:product-lower}
Let $f:X\to X$ and $g:Y\to Y$ be continuous maps
of nonempty compact metric spaces. Then
\[
    \hpolB(f\times g)
    \geqslant
    \hpolB(f)
    +
    \hpolB(g).
\]
\end{prop}

\begin{proof}
First, suppose that
\[
    \hpolB(f)>0
    \qquad\text{and}\qquad
    \hpolB(g)>0.
\]
Fix
\[
    0<s<\hpolB(f),
    \qquad
    0<t<\hpolB(g).
\]

By the equality of Bowen polynomial entropy
and its weighted version, together with the
dynamical Frostman lemma
(see Proposition~4.1 and Lemma~4.2 in~\cite{LZ}),
there exist Borel probability measures $\mu$
on $X$ and $\nu$ on $Y$, positive constants
$C_1,C_2$, positive numbers $\varepsilon_1,
\varepsilon_2$, and integers $N_1,N_2$ such that
\[
    \mu(B_n^f(x,\varepsilon_1))
    \leqslant C_1n^{-s}
\]
for every $x\in X$ and $n\geqslant N_1$, and
\[
    \nu(B_n^g(y,\varepsilon_2))
    \leqslant C_2n^{-t}
\]
for every $y\in Y$ and $n\geqslant N_2$.

Put $ \varepsilon:=\min\{\varepsilon_1,\varepsilon_2\}$ and $N_0:=\max\{N_1,N_2\}$. Consider the product probability measure
$\lambda:=\mu\times\nu$ on $X\times Y$. Using \eqref{eq:product-bowen-balls}, for every
$(x,y)\in X\times Y$ and $n\geqslant N_0$, we obtain
$$\lambda
    \bigl(B_n^{f\times g}((x,y),\varepsilon)\bigr)=
    \mu(B_n^f(x,\varepsilon))
    \nu(B_n^g(y,\varepsilon))
    \leqslant
    C_1C_2n^{-(s+t)}.$$
By Lemma~\ref{pol-mass}, it follows that
$$\hpolB(f\times g,\varepsilon)
    \geqslant s+t.$$
In particular,
$$ \hpolB(f\times g)\geqslant s+t.$$

Since $s$ and $t$ can be chosen arbitrarily
close to the corresponding Bowen polynomial
entropies, we conclude that
\[
    \hpolB(f\times g)
    \geqslant
    \hpolB(f)
    +
    \hpolB(g).
\]
The same argument applies if one or both of
these entropies are infinite, by choosing
arbitrarily large finite values of $s$ or $t$.

It remains to consider the case where at least
one of the two entropies is zero. The coordinate
projections
\[
    \pi_X:X\times Y\to X,
    \qquad
    \pi_Y:X\times Y\to Y
\]
are semiconjugacies between $f\times g$ and
$f$, and between $f\times g$ and $g$, respectively.
Therefore, by Proposition~\ref{prop:properties},
\[
    \hpolB(f\times g)
    \geqslant
    \max\{\hpolB(f),
          \hpolB(g)\}.
\]
If at least one of the two entropies is zero,
this gives the desired inequality.
\end{proof}

Combining Propositions~\ref{prop:product-upper}
and~\ref{prop:product-lower}, we obtain the
following result.

\begin{thrm}\label{thm:product-bounds}
Let $f:X\to X$ and $g:Y\to Y$ be continuous maps
of nonempty compact metric spaces. Then
$$\hpolB(f)+\hpolB(g)\leqslant \hpolB(f\times g)\leqslant
    \min\left\{
    \hpolB(f)
        +\hpoluc(g),
        \hpoluc(f)
        +\hpolB(g)
    \right\}.$$
\end{thrm}

In particular, Bowen polynomial entropy is
superadditive on products. Moreover, the preceding
theorem gives a sufficient condition for its
additivity.

\begin{cor}\label{cor:product-additivity}
Let $f:X\to X$ and $g:Y\to Y$ be continuous maps
of nonempty compact metric spaces. If
\[
    \hpolB(f)
    =
    \hpoluc(f)
\]
or
\[
    \hpolB(g)
    =
    \hpoluc(g),
\]
then
\[
    \hpolB(f\times g)
    =
    \hpolB(f)
    +
    \hpolB(g).
\]
\end{cor}

\begin{proof}
The result follows immediately from
Theorem~\ref{thm:product-bounds}.
\end{proof}

Thus, if Bowen polynomial entropy is strictly
superadditive on a product, the Bowen and upper
capacity polynomial entropies must differ for
both factors.

We will now show that strict superadditivity
can indeed occur. 

To this end, we return to the homeomorphisms constructed
in Section 4. The connection between Bowen polynomial
entropy and Hausdorff dimension established in Theorem~\ref{thm:entropy-fractal-dimensions} extends naturally to their products.

\begin{cor}\label{cor:product-fractal-dimensions}
Let $A,B\subseteq [0,1]$ be nonempty compact sets, and let
$f_A$ and $f_B$ be the corresponding homeomorphisms
defined in Section 4. Then
\[
\hpolB(f_A\times f_B)
=\dim_H(A\times B).
\]
\end{cor}

\begin{proof}
Recall that $X_A=A\times\mathbb S^1$ and
$X_B=B\times\mathbb S^1$.
Since we use the maximum metric on $X_A\times X_B$,
for every $\mathbf{a}\in X_A$ and $\mathbf{b}\in X_B$ we have
\[
B_n^{f_A\times f_B}((\mathbf{a},\mathbf{b}),\varepsilon)
=
B_n^{f_A}(\mathbf{a},\varepsilon)
\times B_n^{f_B}(\mathbf{b},\varepsilon).
\]

Applying Lemma~\ref{lem:bowen-balls-fractal} to both factors, we obtain

$$B_{A\times B}\left((x,y),\frac{\varepsilon}{2n}\right)
\times
B_{\mathbb T^2}\left((\theta,\varphi),
\frac{\varepsilon}{2}\right)
\subseteq
B_n^{f_A\times f_B}((\mathbf{a},\mathbf{b}),\varepsilon)
\subseteq
B_{A\times B}\left((x,y),\frac{4\varepsilon}{n}\right)
\times
B_{\mathbb T^2}\left((\theta,\varphi),\varepsilon\right),$$
where $\mathbf{a}=(x,\theta)$, $\mathbf{b}=(y,\varphi)$,
$0<\varepsilon<1/3$ and $n\geqslant 2$.
Here we identify $X_A\times X_B$ with
$(A\times B)\times\mathbb T^2$.

These are precisely the estimates needed in the proof
of the Bowen polynomial entropy equality in Theorem~\ref{thm:entropy-fractal-dimensions}. The same argument applies with $A\times B$ in place
of $A$ and $\mathbb T^2$ in place of $\mathbb S^1$,
with the covering constant $K_\varepsilon$ replaced
by $K_\varepsilon^2$.
Consequently,
\[
\hpolB(f_A\times f_B)
=\dim_H(A\times B).
\]
\end{proof}

In view of Theorem~\ref{thm:entropy-fractal-dimensions} and Corollary~\ref{cor:product-fractal-dimensions}, the failure of additivity of Bowen polynomial entropy can be
deduced from the corresponding property of Hausdorff
dimension. Indeed, there exist nonempty compact sets
$A,B\subseteq[0,1]$ such that
\[
\dim_H A=\dim_H B=0,
\qquad
\dim_H(A\times B)=1
\]
(see Example 3.2.3 in \cite{BP}).

The following theorem shows that strict superadditivity
may occur even when the two factors are identical
and every point of the phase space is recurrent.

\begin{thrm}
There exist a compact metric space $X$ and a
homeomorphism $f:X\to X$ such that
\[
\hpolB(f)=0,
\qquad
\hpolB(f\times f)=1.
\]
Moreover, every point of $X$ is recurrent.
\end{thrm}

\begin{proof}
Let $A,B\subseteq[0,1]$ be the compact sets
described above and put $C:=A\cup B$.
By the finite stability of Hausdorff dimension,
$$\dim_H C=\max\{\dim_H A,\dim_H B\}=0.$$

Consider the homeomorphism $f_C:X_C\to X_C$
defined in Section 4, where $X_C=C\times\mathbb S^1$.
By Theorem~\ref{thm:entropy-fractal-dimensions},
\[
\hpolB(f_C)=\dim_H C=0
\]
and
\[
\hpoluc(f_C)
=\overline{\dim}_B C\leqslant 1.
\]

Since $A\times B\subseteq C\times C$, by
Corollary~\ref{cor:product-fractal-dimensions} and the monotonicity of Hausdorff
dimension we obtain
\[
\hpolB(f_C\times f_C)
=\dim_H(C\times C)
\geqslant \dim_H(A\times B)=1.
\]

On the other hand, Theorem~\ref{thm:product-bounds} gives
$$
\hpolB(f_C\times f_C)
\leqslant \hpolB(f_C)
+\hpoluc(f_C)\leqslant 1.$$
Combining the two inequalities, we conclude that
$$\hpolB(f_C\times f_C)=1.$$

Finally, for every $x\in C$, the restriction of
$f_C$ to the invariant circle $\{x\}\times\mathbb S^1$
is a rotation. Hence every point of $X_C$ is recurrent.
\end{proof}

\begin{remark}
The preceding example also shows that both upper
bounds in Theorem~\ref{thm:product-bounds} are sharp. Indeed, the estimates
in the proof imply that
$$\hpoluc(f_C)=1.$$
Consequently,
$$
\hpolB(f_C\times f_C)
=\hpolB(f_C)
+\hpoluc(f_C)=\hpoluc(f_C)
+\hpolB(f_C)=1.$$
In particular, the failure of additivity of Bowen
polynomial entropy need not be related to the
presence of wandering points or to differences
between the dynamics of the two factors.
\end{remark}

\vspace{5mm}
\textbf{Declaration on the use of artificial intelligence}\\
During the preparation of this paper, the authors used ChatGPT (OpenAI) as
a research assistant to explore mathematical ideas, develop and refine
arguments, and improve the presentation of the results. The research
process was guided by the authors, who critically evaluated the
AI-generated suggestions. All mathematical statements and proofs were
carefully reviewed and verified by the authors, who take full
responsibility for the content of the paper.

\end{document}